\documentclass[conf]{new-aiaa}
\usepackage[utf8]{inputenc}

\usepackage{graphicx}
\usepackage{amsmath}

\usepackage{amssymb}
\usepackage[version=4]{mhchem}
\usepackage{siunitx}
\usepackage{longtable,tabularx}
\usepackage{comment}
\usepackage{algorithm}
\usepackage[noend]{algpseudocode}
\usepackage{nicefrac, xfrac}
\usepackage{subcaption}
\usepackage{lettrine}

\title{
Fast Fuel-Optimal Control of Linear Systems with Multiple Impulsive and Low-Thrust Actuators
}

\author{Matthew Hunter\footnote{PhD Candidate, Department of Aeronautics and Astronautics, 496 Lomita Mall.} and Simone D'Amico\footnote{Associate Professor, Department of Aeronautics and Astronautics, 496 Lomita Mall. AIAA Associate Fellow.}}
\affil{Stanford University, Stanford, CA, 94305}

\begin{document}

\maketitle

\begin{abstract}
This paper presents a fast, novel algorithm for multi-actuator optimal control of Linear Time-Variant (LTV) systems over a finite control horizon with magnitude constraints. The approach poses both impulsive and continuous control actions in identical dynamic models to accommodate an arbitrary number and type of actuators into a single concise formulation of control. This formulation is then analyzed using reachable set theory, an indirect optimization methodology for norm-like cost functions that compares the dynamic effect of all control actions over a given time period. Redefining the control problem with respect to reachable sets enables the identification of analytical optimality conditions for maneuver timing, direction, and magnitude. This includes conditions specifically for maneuvers operating at their maximum magnitude, overcoming limitations of indirect techniques in the literature that struggle to numerically converge to optimal bang-bang continuous control laws. These advances are used to design a computationally efficient control solver that produces maneuver plans with global or local optimality and guaranteed magnitude constraint satisfaction. Algorithm optimality and computational efficiency are validated against solvers from the literature through Monte Carlo analysis of Distributed Space System (DSS) scenarios. Limits in DSS propellant drive an interest in supplementing propulsion with more-efficient maneuvers of restricted control authority like electric propulsion, a problem directly addressed by the proposed approach.
\end{abstract}

\section{Introduction}

\begin{figure}[t]
    \centering
    \includegraphics[width=0.75\linewidth]{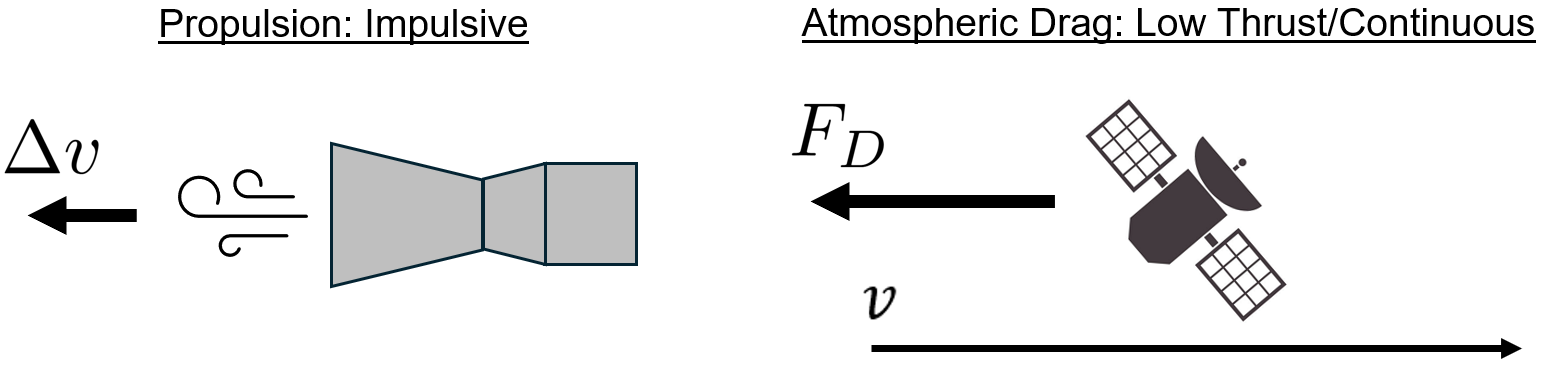}
    \caption{Examples of spacecraft actuation systems applicable to this work. Cold-gas propulsion is modeled as a relatively short-duration, instantaneous change in velocity $\Delta v$, while atmospheric drag is modeled as a longer duration, low magnitude force $F_D$ acting opposite the direction of motion $\boldsymbol{v}$.  }
    \label{fig: maneuver examples}
\end{figure}

\lettrine[lines=2]{T}{he} fuel-optimal control of Linear Time-Variant (LTV) systems has long been an important topic across many industries. Here, the term ``fuel-optimal'' refers to the minimum quantity of an actuation resource required to accomplish a desired change in state over a specified time period. Simple LTV models of nonlinear dynamics enable optimal control solvers to incorporate operational constraints of increasing fidelity, and in turn augment iterative techniques such as Model Predictive Control (MPC) to satisfy nonconvex mission constraints. One well-suited application is spacecraft control, where Keplerian LTV models accurately describe absolute and relative orbital motion, and of particular interest to this work are Distributed Space Systems (DSS), which use multiple spacecraft in coordination to accomplish objectives that are infeasible for a single spacecraft. Satellite swarms commonly incorporate smaller, cheaper spacecraft to lower mission cost, introducing restrictions on propellant and computational processing that limit mission lifetime and autonomy. These restrictions drive an interest in a variety of different DSS actuation systems as illustrated in Fig. \ref{fig: maneuver examples}, including approximately-impulsive cold-gas thrusters, electric propulsion that offers lower specific impulse at restricted control authority, and atmospheric drag whose low-magnitude effect can be modulated on-board through changes in spacecraft attitude with negligible propellant.

The state of the art on control of LTV systems can be broadly categorized by two maneuver models, impulsive and continuous, and three solution strategies, closed-form solutions, direct optimization, and indirect optimization. Beginning with maneuver models, the majority of previous works use the impulsive approximation, meaning short in duration or instantaneous with respect to orbital period. Continuous maneuvers do not fit this approximation due to increased duration and often restricted magnitude. Concerning solution methodologies, closed-form solutions are often used for on-board control as they are numerically tractable, easy to test, often robust against dynamic perturbations, and have a significant proven flight heritage, including PRISMA and TanDEM-X \cite{damico_phd}. However, the assumptions required to derive analytical solutions restrict their applicability and optimality to specific use-cases, parameterizations, and dynamic environments. In contrast, direct optimization solves general control problems by discretizing maneuver times, directions, magnitudes, and constraints as optimization variables. This increase in generality corresponds to an increase in required computations, as the solver optimizes a large number of variables without insight into maneuver optimality. Indirect optimization attempts to blend algorithmic efficiency with generality, defining the necessary and sufficient conditions of optimality for a general class of control problem to find a global provably-optimal solution. The computational savings over direct methods depend on the optimality conditions identified and optimization variables chosen.

The literature contains many works that restrict their scope to a single maneuver model to find simple algorithms that minimize cost. Impulsive approaches often incorporate primer-vector theory as an indirect optimization methodology, using Lawden's ``primer vector'' to dictate control input through Pontryagin’s maximum principle and pose optimal control as a two-point boundary value problem (TPBVP) that satisfies a set of analytical conditions on the primer vector \cite{lawden}. More recent extensions leverage reachable set theory to produce globally fuel-optimal maneuver plans for norm-like cost functions with sufficient numerical efficiency for DSS on-board applications \cite{gilbert,koenig_RST,chernick,hunter_hybrid}. Continuous maneuver approaches are less developed due to the additional complexities of maneuver duration and variable magnitude. Applications of primer vector theory have revealed an optimal bang-bang control law that suffers from poor convergence, which authors have mitigated by posing the problem as energy-optimal through the homotopic approach and defining a switching structure of the control law a-priori \cite{marec2012optimal,tang,yang,li}. This insight into optimal maneuvering has also advanced more computationally efficient approaches with approximate optimality, including closed-form DSS feedback controllers and Sequential Convex Programming (SCP) \cite{yan,hofmann,nurre}. Furthermore, generic interior point solvers can solve the TPBVP with provable optimality and convergence, but quickly become numerically intensive for the control horizons required for effective low-thrust maneuvering \cite{Acikmese,shouman}. 

A variety of iterative control techniques exist that can efficiently handle multiple forms of actuation at varying weighted costs. SCP treats maneuver timing and control horizon as decision variables rather than discretizing the entire control horizon, but must set a defined number of maneuver times a-priori \cite{mao,szmuk}. MPC breaks the control horizon into segments through a receding horizon strategy to reduce the number of optimization variables and converges to the final state with a terminal cost, but this requires tuning of weights in the cost function to trade-off maneuver efficiency with final state accuracy \cite{celestini,catanoso}. Furthermore, these SCP and MPC strategies cannot prove or bound optimality. Control laws derived using Linear Quadratic Regulator (LQR), Hamilton-Jacobi-Bellman (HJB), and dynamic programming techniques are provably-optimal, but also require hyperparameter tuning and often involve re-derivation for more complicated use-cases \cite{sobiesiak,sharifi,niccolai,heydari}.

In contrast, this work proposes a novel approach to a general control problem, considering an arbitrary number of actuators each with its own specific impulse, type of actuation, and maximum magnitude. The problem is formulated as a discretized linear time-varying dynamic system under norm-like cost functions and maneuver magnitude constraints. Short duration maneuvers are approximated as instantaneous, while long duration continuous control profiles are approximated as a set of constant-magnitude extended maneuvers of duration defined a-priori. The result is a maneuver planner that efficiently solves multi-actuator control with local or global optimality, using significantly less computational effort than direct methods without requiring a reduction in problem size or fidelity. Therefore, this paper makes three major contributions to the state of the art, detailed and arranged as follows. 
\begin{itemize}
    \item First, an indirect optimization methodology known as reachable set theory is extended to magnitude-constrained, multiple actuator control. Necessary conditions for optimal maneuver timing, direction, and magnitude are identified by splitting the control problem into two components: maneuvers that explicitly interact with the magnitude constraint and scale nonlinearly with cost, and maneuvers that implicitly satisfy the magnitude constraint and scale linearly with cost.
    \item Second, a novel indirect optimization algorithm is proposed to extend a proven single-actuator, reachable set approach to the multi-actuator problem. The proposed solver  iteratively refines a guess of the optimal maneuver times rather than optimizing the entire problem at once. This provides significant gains in computational efficiency over direct methods without a significant loss in global optimality.
    \item Third, the proposed solver's optimality, computational efficiency, and robustness to initial conditions are illustrated for a relevant DSS use case and then validated numerically through Monte Carlo analysis against state of the art control solution techniques.
\end{itemize}

\section{Problem Definition}

This paper addresses the impulsive and continuous control of linear time-varying dynamic systems, an extension of the same general problem addressed previously by Koenig and D'Amico for a single impulsive actuator of unconstrained magnitude \cite{koenig_RST}. Throughout this work, references will be made to this prior work and denoted with the prefix ``KD'' to avoid duplication of material and to make the contributions of this work distinct. Therefore, the general optimal control problem considered by this work (KD Eq. (4)) is defined as
\begin{align}
    \text{minimize: }& \int_{t_0}^{t_f} f(\boldsymbol{u}'(\tau),\tau)d\tau \label{eq: single actuator continuous problem} \\
    \text{subject to: }& \boldsymbol{\omega} = \boldsymbol{x}_f - \boldsymbol{\Phi}(t_0)\boldsymbol{x}_0 = \int_{t_0}^{t_f} \boldsymbol{\Gamma}(\tau)\boldsymbol{u}'(\tau)d\tau, \nonumber
\end{align}
where $\boldsymbol{x}_0 \in \mathbb{R}^n$ is the initial state at $t_0$, $\boldsymbol{x}_f \in \mathbb{R}^n$ is the final state at $t_f$, $\boldsymbol{\Phi}(t) \in \mathbb{R}^{n \times n}$ is the State Transition matrix that propagates a given state from time $t$ to $t_f$, $\boldsymbol{B}(t) \in \mathbb{R}^{n \times m}$ converts control accelerations $\boldsymbol{u}'(t) \in \mathbb{R}^m$ to changes in state $\boldsymbol{x}$, non-zero pseudostate $\boldsymbol{\omega}$ combines the control problem's invariants, $\boldsymbol{\Gamma}(t) = \boldsymbol{\Phi}(t)\boldsymbol{B}(t)$ translates control actions to changes in final state, and cost function $f$ is piecewise-defined as a set of norm-like functions, such as the L2 and L1 norms (KD Table I), over an arbitrary number of mutually exclusive intervals. 

This work considers both impulsive and continuous control actions from an arbitrary number of control sources, described by the two following models. Control actions can be approximated as impulsive, or instantaneous changes in state, when the time required to complete each maneuver is short with respect to the secular and long-term periodic effects present in $\boldsymbol{\Phi}(t)$. Time-varying control actions can be expressed as a set of $k$ impulses, given as
\begin{equation}
	\int_{t_0}^{t_f} \boldsymbol{u}'(\tau) d\tau = \sum_{j=1}^k \int_{t_0}^{t_f} \boldsymbol{u}_{j} \delta (\tau-t_j) d\tau = \sum_{j=1}^k \boldsymbol{u}_j, \label{eq: impulsive maneuvers}
\end{equation}
where $\delta$ denotes the Dirac delta function. The dynamic effect of impulsive control actions can then be expressed as
\begin{equation}
    \int^{t_f}_{t_0} \boldsymbol{\Gamma}(\tau) \boldsymbol{u}'(\tau) d\tau = \sum_{j=1}^k \boldsymbol{\Gamma}(t_j) \boldsymbol{u}_j = \sum_{j=1}^k \Tilde{\boldsymbol{\Gamma}}(t_j) \boldsymbol{u}_j,
\end{equation}
where $\Tilde{\boldsymbol{\Gamma}}$ is used to concisely express actuators under different dynamics models. Not all maneuvers are accurately described by the impulsive approximation. Control actions of extended duration and small magnitude may need integration to properly model the dynamic effect. Time-varying non-impulsive control actions can be expressed as a set of $k$ maneuvers of constant magnitude and equal duration $\Delta t$, given with the resulting dynamic effect as
\begin{equation}
    \int_{t_0}^{t_f} \boldsymbol{u}'(\tau) d\tau = \sum_{j=1}^k \int^{t_{j}+\Delta t}_{t_j} \boldsymbol{u}'_{j} d\tau = \sum_{j=1}^k \Delta t \boldsymbol{u}'_{j} = \sum_{j=1}^k \boldsymbol{u}_{j}, \label{eq: continuous maneuver}
\end{equation}
\begin{equation}
    \int^{t_f}_{t_0} \boldsymbol{\Gamma}(\tau)\boldsymbol{u}'(\tau) d\tau = \sum_{j=1}^k \left( \int_{t_j}^{t_{j}+\Delta t} \boldsymbol{\Gamma}(\tau) d\tau \right) \boldsymbol{u}_{j} = \sum_{j=1}^k \Tilde{\boldsymbol{\Gamma}}(t_j) \boldsymbol{u}_j.
\end{equation}
This result is mathematically identical to that of impulsive maneuvering. However, note that the similarity is only realized by defining maneuvers to be of equal duration and constant magnitude a-priori. This approximation gains fidelity compared against a continuous control profile as $k \rightarrow \infty$. The LTV dynamic system presented in Eq. (\ref{eq: single actuator continuous problem}) is then expanded to accommodate an arbitrary number of unique control sources with differing dynamics. Thus, the control problem considered by this paper is expressed as
\begin{align}
    \text{minimize: }& c = \sum\nolimits_{i \in A, j=1}^{k_i} I_{sp,i} f_{i}(\boldsymbol{u}_{i,j},t_{i,j}) \label{eq: full problem} \\ 
    \text{subject to: }& \boldsymbol{\omega} = \sum\nolimits_{i \in A, j=1}^{k_i} \Tilde{\boldsymbol{\Gamma}}_i(t_{i,j})\boldsymbol{u}_{i,j}, \hspace{1.5mm} f_{i}(\boldsymbol{u}_{i,j},t_{i,j}) \leq b_i, \nonumber
\end{align}
where subscript $i$ denotes the dynamic model and properties of a specific actuator $i$, all $t_0 \leq t_{i,j} \leq t_f$, $c$ is the minimum cost objective, $A$ is the set of actuators, $I_{sp,i}$ is the rate of cost or the inverse of physical specific impulse, $b_i$ is the maximum allowable magnitude for any single maneuver, and $\sum\nolimits_{i \in A, j=1}^{k_i} = \sum\nolimits_{i \in A}\sum\nolimits_{j=1}^{k_i}$ for simplicity. 

Four important assumptions are made in this formulation that qualify the derived conditions for optimal maneuver timing, direction, and magnitude in later sections. First, the objective is a simple summation of norm-like functions and is itself a norm-like function, and different cost functions may be defined for each actuator. Second, each actuator is assumed to act independently without maneuver coupling constraints, such that all actuators may be used simultaneously. Third, this formulation discretizes the problem dynamics and control domain, and the resulting optimality conditions and optimal maneuver plans are not necessarily generalizable to a fully continuous dynamic system. Fourth, the actuator magnitude constraints $b_i$ are time invariant and indirectly place an upper bound on the cost of any single maneuver in the objective.

While Eq. (\ref{eq: full problem}) is convex and solvable using generic direct methods, the required computational effort scales poorly when considering a particularly large set of times $t_{i,j}$ or set of actuators $A$. Therefore, the remainder of this paper will reformulate Eq. (\ref{eq: full problem}) to apply indirect methods and optimize the problem through a set of optimality conditions that are far more numerically tractable and robust, without loss of solution fidelity.

\section{Reachable Set Theory}

\subsection{Reachable Sets}

The development of the reachable sets and reformulation of Eq. (\ref{eq: full problem}) in this section mirrors the formulation steps taken by Koenig and D'Amico \cite{koenig_RST}. The novelty of this work is demonstrating that this procedure can be extended to multiple actuators with or without the impulsive approximation and deriving a more extensive set of optimality conditions than found previously for impulsive, single actuator control. Let $U_i(c,t)$ be the set of control actions $\boldsymbol{u}_i$ from actuator $i$ with a cost no greater than $c$ and magnitude no greater than $b_i$ at time $t$, defined as
\begin{equation}
    U_i(c,t) = \{\boldsymbol{u}_i: I_{sp,i} f_i(\boldsymbol{u}_i,t) \leq c, f_i(\boldsymbol{u}_i,t) \leq b_i \}. \label{eq: U}
\end{equation}
Note that $b_i$ places an upper bound on the size of $U_i(c,t)$, and increasing $c$ beyond this bound does not change the resulting set. Let $S_i(c,t)$ be the set of all pseudostates that can be reached by a single maneuver $\boldsymbol{u}_i$ from actuator $i$ of cost no greater than $c$ at time $t$, given as
\begin{align}
    S_i(c,t) &= \{\boldsymbol{y}_i: \boldsymbol{y}_i = \Tilde{\boldsymbol{\Gamma}}_i(t)\boldsymbol{u}_i, \boldsymbol{u}_i \in U_i(c,t) \}. \label{eq: S_i(c,t)}
\end{align}
$S_i(c,t)$ is generally not convex. Let $T_i = \{t_{i,j}: t_0 \leq t_{i,j} \leq t_f \}$ be the discontinuous set of times $t_{i,j}$ for admissible control actions from actuator $i$ in a control window bounded by $t_0$ and $t_f$. Note that for non-impulsive maneuvering, no time $t_{i,j}$ may occur within $\Delta t$ of any other time in $T_i$. Let $A$ be the set of actuators admissible in the control window and $T$ be the combined set of admissible control times from all actuators. Then, the set of all pseudostates that can be reached by a single maneuver of cost no greater than $c$ from any actuator in $A$ at any time in $T$, is defined as
\begin{align}
    S(c,T) &= \cup_{i \in A, \hspace{0.5mm} t_{i,j} \in T_i}  S_i(c,t_{i,j})), \label{eq: S(c,T)} 
\end{align}
which is also generally non-convex. Let $S^*(c,T)$ be the set of pseudostates that can be reached by $\sum_{i \in A} k_i \geq 1$ control actions of individual magnitude no greater than $b_i$ and combined cost no greater than $c$ at times in $T$, defined equivalently as
\begin{align}
    S^*(c,T) &= \{\boldsymbol{z}: \boldsymbol{z} = \sum\nolimits_{i \in A, j=1}^{k_i} \hspace{-1mm} \Tilde{\boldsymbol{\Gamma}}_{i}(t_{i,j})\boldsymbol{u}_{i,j}, t_{i,j} \in T, \boldsymbol{u}_{i,j} \in U_{i}(c_{i,j},t_{i,j}), \sum\nolimits_{i \in A, j=1}^{k_i} c_{i,j} = c \} \label{eq: S* base}  \\
    &= \{\boldsymbol{z}: \boldsymbol{z} = \sum\nolimits_{i \in A, j=1}^{k_i} \alpha_{i,j} \boldsymbol{y}_{i,j}, \boldsymbol{y}_{i,j} \in S(c,T), \alpha_{i,j} \geq 0, \sum\nolimits_{i \in A, j=1}^{k_i} \alpha_{i,j} = 1 \}. \label{eq: S* convex hull} 
\end{align}
This shows that $S^*(c,T)$ is a linear combination and convex hull of the pseudostates in $S(c,T)$. $S^*(c,T)$ is effectively a Minkowski sum of individual actuator reachable sets, given the positive homogeneity of norm-like cost function $f_i$, and has an almost identical formulation to the reachable set derived in previous works for a single impulsive actuator \cite{koenig_RST,chernick}.

\subsection{Problem Reformulation}
\begin{figure}[t!]
    \centering
    \includegraphics[width=0.7\linewidth]{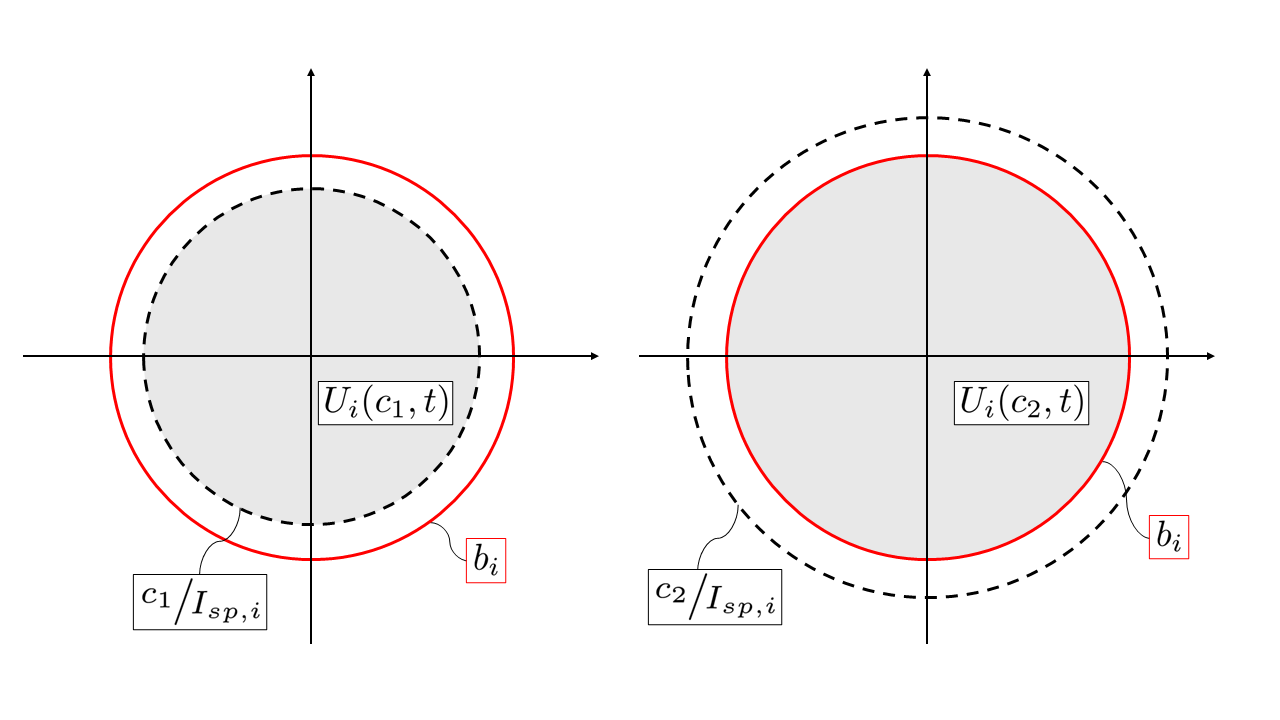}
    \caption{2-dimensional set of control actions $U_i$ for actuator $i$ under an L2-norm cost function and magnitude constraint $b_i$. $U_i$ scales linearly with cost $c_1$ when $f_i(\boldsymbol{u}_i,t) \leq b_i$ (left), but changes to nonlinear when cost $c_2$ increases beyond $f_i(\boldsymbol{u}_i,t) = b_i$ (right).}
    \label{fig: magnitude constraint}
\end{figure}

Returning to the optimal control problem in Eq. (\ref{eq: full problem}), the set $S^*(c,T)$ in Eq. (\ref{eq: S* convex hull}) completely describes the dynamic constraint, and the scalar $c$ that linearly scales $S^*(c,T)$ such that its boundary contains $\boldsymbol{\omega}$ is the minimum or optimal cost. This interpretation (KD Eq. (36)) is realized as
\begin{equation}
    \text{minimize: } c \hspace{5mm} \text{subject to: } \max_{\boldsymbol{z} \in S^*(c,T)} \boldsymbol{\lambda}^T\boldsymbol{z} \geq \boldsymbol{\lambda}^T\boldsymbol{\omega}, \label{eq: RST min}
\end{equation}
where $\boldsymbol{\lambda}$ is a supporting hyperplane of the boundary of $S^*(c,T)$. The dynamic constraint can then be expanded to a function of individual maneuvers to define optimality conditions. Unlike the unconstrained actuator problem, not all individual maneuvers are linearly-scaling at total problem cost $c$, as increasing $f_i(\boldsymbol{u}_i,t)$ beyond $b_i$ does not change the size of $U_i$. This property is illustrated in Fig. \ref{fig: magnitude constraint}. Therefore, the reachable set will be separated into linear and nonlinear components. Let $T^b$ be a subset of the times in $T$ where $c_{i,j} \geq I_{sp,i} b_i \hspace{1mm} \forall t_{i,j} \in T^b$ in Eq. (\ref{eq: S* base}), such that maneuvers do not scale linearly due to the magnitude constraints $b_i$, and $c^b$ be the total cost of these maneuvers. Let $T^l$ be the subset of the times in $T$ that are not in $T^b$ where maneuver effect scales linearly, or $c_{i,j} < I_{sp,i} b_i \hspace{1mm} \forall t_{i,j} \in T^l$ in Eq. (\ref{eq: S* base}). The dynamic constraint is now separated into components as
\begin{equation}
    \max_{\boldsymbol{z} \in S^*(c,T)} \hspace{-1mm} \boldsymbol{\lambda}^T\boldsymbol{z} = \hspace{-2mm} \max_{\boldsymbol{z} \in S^*(c-c^b,T^l)} \hspace{-3mm} \boldsymbol{\lambda}^T\boldsymbol{z} + \max_{\boldsymbol{z}^b \in S^*(c^b,T^b)} \hspace{-3mm} \boldsymbol{\lambda}^T\boldsymbol{z}^b, \label{eq: constraint expansion}
\end{equation}
where $T^l \cup T^b = T$ and $T^l \cap T^b = \emptyset$. This introduces $T^b$ and related cost $c^b$ as unknown optimization variables. The expansion can be made without loss of generality assuming the optimal choice of $T^b$ and $c^b$, and the optimal choice may not be unique. Defining a contact function generally as
\begin{equation}
    g_Z(\boldsymbol{\lambda}) = \max_{\boldsymbol{z} \in Z} \boldsymbol{\lambda}^T\boldsymbol{z},
\end{equation}
for an arbitrary set $Z$, Eq. (\ref{eq: RST min}) is reformulated as an implicitly-constrained Second-Order Cone Program (SOCP) dual (KD Eq. (39)), given as
\begin{align}
    \text{maximize: }& \frac{\boldsymbol{\lambda}^T\boldsymbol{\omega}}{\frac{1}{\Bar{c}} (g_{S^*(\Bar{c}-c^b,T^l)} (\boldsymbol{\lambda}) + g_{S^*(c^b,T^b)} (\boldsymbol{\lambda}))}, 
\end{align}
using normalizing constant $\Bar{c} \approx c$ as an unknown optimization variable. The SOCP can then be more simply defined after algebraic reformulation, using the linear relations within the reachable set at times in $T^l$, as
\begin{align}
    \text{maximize: }& \boldsymbol{\lambda}^T\boldsymbol{\omega} \label{eq: RST SOCP} \\
    \text{subject to: }& \frac{1}{\Bar{c}} \hspace{-0.5mm} \left( \max_{i \in A, t_{i,j} \in T^l} g_{S_i(\Bar{c}-c^b,t_{i,j})}(\boldsymbol{\lambda}) + g_{S^*(c^b,T^b)} (\boldsymbol{\lambda}) \right) \hspace{-0.5mm} \leq \hspace{-0.5mm} 1. \nonumber
\end{align}

\subsection{Optimality Conditions}

\begin{figure}[t!]
    \centering
    \includegraphics[width=0.75\linewidth]{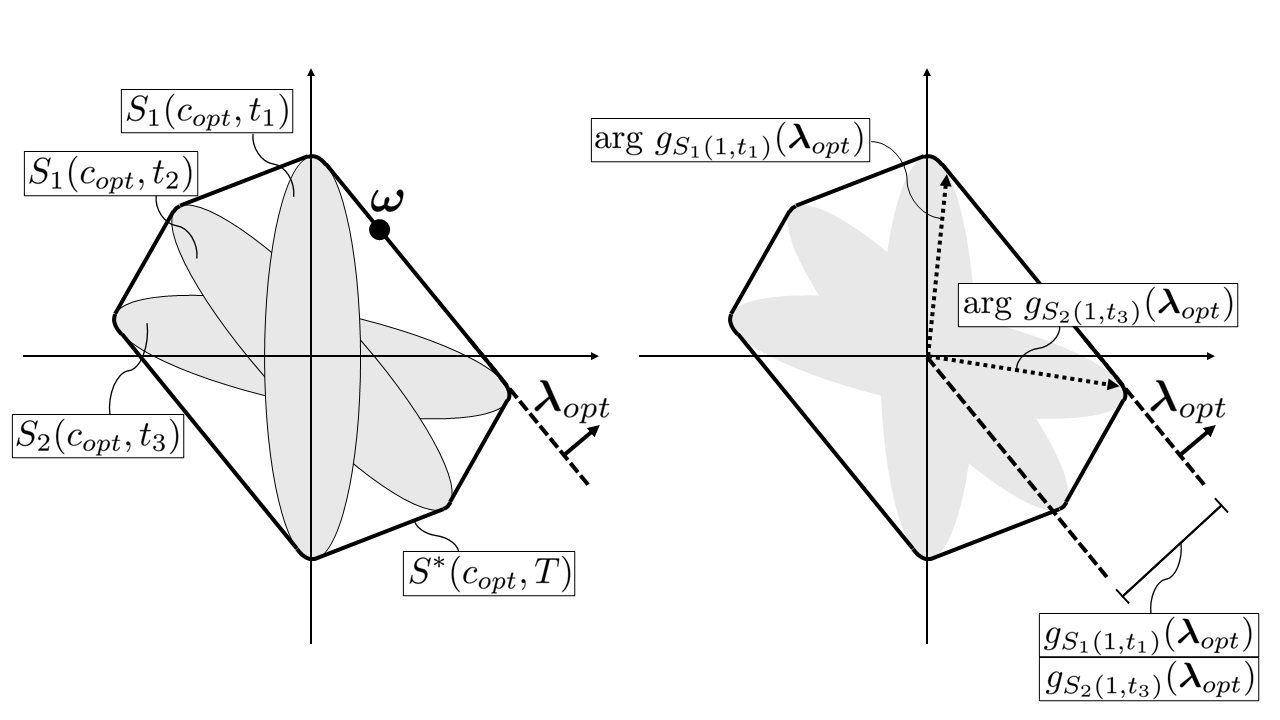}
    \caption{2-dimensional reachable set formed as convex hull of states reached by single maneuvers at times $t_1 < t_2 < t_3$ from actuators 1 and 2 (left). Optimality conditions evaluated on the boundary of $S^*(1,T)$ through contact functions (right). }
    \label{fig: unconstrained}
\end{figure}

The optimality conditions for multi-actuator control are similar but distinct from those for a single impulsive actuator of unconstrained magnitude. It is worth noting again here that these conditions are derived from the discretized control problem in Eq. (\ref{eq: full problem}) and may not apply to truly continuous control inputs in full generality. Additionally, these conditions assume an optimal division of $T$ into $T^l$ and $T^b$ resulting from the expansion in Eq. (\ref{eq: constraint expansion}). First, $c_{opt}$ is the minimum cost to reach $\boldsymbol{\omega}$ if and only if $\boldsymbol{\omega}$ is on the boundary of $S^*(c_{opt},T)$, defined as the supporting hyperplane of $S^*(c_{opt},T)$ that is perpendicular to $\boldsymbol{\lambda}_{opt}$. Second, a maneuver in an optimal maneuver plan will never have a magnitude greater than $b_i$, as increasing $f_i(\boldsymbol{u},t)$ beyond $b_i$ does not change the size of $S_i$ and must be sub-optimal. Therefore, $c^b$ must be quantified as $c^b = \sum\nolimits_{i \in A, j=1}^{k_i^b} I_{sp,i} b_i$, where $k_i^b$ is the number of control actions in $T^b$ for actuator $i$. This result is a bang-bang optimal control law that matches previous results in the literature found through primer vector theory \cite{li}. The contact function for maneuvers at all $t_{i,j} \in T^b$ can then be evaluated analytically for an arbitrary $\boldsymbol{\lambda}$ as
\begin{equation}
    g_{S^*(c^b,T^b)} (\boldsymbol{\lambda}) = \sum\nolimits_{i \in A, j=1}^{k_i^b} g_{S_i(I_{sp,i} b_i,t_{i,j})} (\boldsymbol{\lambda}), \label{eq: bounded contact function}
\end{equation}
using the definition of $S^*$ in Eq. (\ref{eq: S* base}). Furthermore, $S^*(c_{opt},T)$ must scale linearly for all $c \leq c_{opt}$, as individual maneuver magnitudes in $S^*(c_{opt},T)$ cannot exceed $b_i$ and must scale linearly for all magnitudes below $b_i$. Third, control actions should only occur at times in $T^b$ or when $g_{S_i(1,t)}(\boldsymbol{\lambda}_{opt})$ reaches its maximum value at times in $T^l$, as shown in the constraint of Eq. (\ref{eq: RST SOCP}). Fourth, all control actions should be in the direction of $\text{arg }g_{S_i(1,t)}(\boldsymbol{\lambda}_{opt})$. The third and fourth conditions can be evaluated for an arbitrary $\boldsymbol{\lambda}$ and L2-norm cost function through the Cauchy Schwarz inequality, given as
\begin{align}
    g_{S_i(1,t)}(\boldsymbol{\lambda}) =& \hspace{0.5mm} g_{U_i(1,t)}(\Tilde{\boldsymbol{\Gamma}}_i^T(t) \boldsymbol{\lambda}) = \frac{1}{I_{sp,i}} ||\Tilde{\boldsymbol{\Gamma}}_i^T(t) \boldsymbol{\lambda}||_2, \hspace{-0.5mm} \label{eq: g_U} \\
    \text{arg }g_{U_i(1,t)}&(\Tilde{\boldsymbol{\Gamma}}_i^T(t) \boldsymbol{\lambda}) = \Tilde{\boldsymbol{\Gamma}}_i^T(t) \boldsymbol{\lambda} / ||\Tilde{\boldsymbol{\Gamma}}_i^T(t) \boldsymbol{\lambda}||_2, \label{eq: arg g_U}
\end{align}
where Eq. (\ref{eq: g_U}) holds for $t \in T^l$. These optimality conditions are visualized in Fig. \ref{fig: unconstrained}.
Fifth, the magnitude-unconstrained problem is guaranteed to have an optimal control profile with no more than $n$ maneuvers if $\boldsymbol{\omega}$ is reachable \cite{koenig_RST}. This guarantee cannot be made when any $b_i < \infty$, implying that optimal maneuvers may occur at times when $g_{S_i(1,t)}(\boldsymbol{\lambda}_{opt})$ is not at its maximum value in $T$. Sixth, given that optimal control actions must occur when $g_{S_i(1,t)}(\boldsymbol{\lambda}_{opt})$ reaches its maximum value in $T^l$, all control actions occurring at times in $T^b$ must satisfy
\begin{equation}
    g_{S(1,t')}(\boldsymbol{\lambda}) \geq g_{S(1,t)}(\boldsymbol{\lambda}) \hspace{2mm} \forall t' \in T^b, t \in T^l. 
\end{equation}
In other words, maneuvers at times in $T^b$ must approach $\boldsymbol{\omega}$ with equal or greater efficiency than maneuvers at times in $T^l$. This follows logically, as optimal maneuvering should maximize the effect of more efficient maneuvers before using less efficient maneuvers. 

\section{Proposed Solver}

The optimality conditions presented above are leveraged by this work to design a computationally-efficient solver for the magnitude-constrained, multi-actuator control problem in Eq. (\ref{eq: full problem}). The proposed solver is inspired by the single actuator methodology proposed by Koenig and D'Amico and will share the same three major components: Initialization, Iterative Refinement, and Control Input Extraction \cite{koenig_RST}. This methodology iteratively optimizes the set of optimal maneuver times and the normalization quantity $\Bar{c}$ by expressing the left-hand side of the dynamics constraint in Eq. (\ref{eq: RST SOCP}) as
\begin{equation}
    \hspace{-2.5mm} \frac{1}{\Bar{c}} \hspace{-0.5mm} \left( \max_{i \in A, t \in T^l_{est}} \hspace{-2mm} g_{S_i(\Bar{c}-c^b,t)}(\boldsymbol{\lambda}) \hspace{-0.5mm} + \hspace{-0.5mm} \max_{\boldsymbol{\lambda}' \in \boldsymbol{\Lambda}} \boldsymbol{\lambda}^T\text{arg} \hspace{0.5mm} g_{S^*(c^b,T^b)} (\boldsymbol{\lambda}') \right) \hspace{-1.5mm} \label{eq: solver constraint}
\end{equation}
where the set $T^l_{est}$ is a subset of $T^l$ and current guess of the optimal maneuver times in $T^l$ and the set $\boldsymbol{\Lambda}$ is introduced to provide a subset of the pseudostates in $g_{S^*(c^b,T^b)} (\boldsymbol{\lambda})$. This strategy enables the SOCP to optimize $g_{S^*(c,T)} (\boldsymbol{\lambda})$ using a small set of variables rather than every individual maneuver in $T^b$ and converge to a local or global optimum. The structure of the proposed solver is outlined in Algorithm \ref{alg: solver}.
\begin{comment}
\begin{figure}
    \centering
    \includegraphics[width=0.96\linewidth]{Figures/solverBlockDiagram.png}
    \caption{Overall structure of proposed solver.}
    \label{fig: solver block diagram}
    \vspace{-3mm}
\end{figure}
\end{comment}

\begin{algorithm} [b!]
\caption{Multi-Actuator Solver} \label{alg: solver}
\begin{algorithmic} [1]
    \Statex $\textbf{Input: } \boldsymbol{\omega}, \epsilon_{cost}, \epsilon_{remove}, N, T_i, {I_{sp,i}, b_i} \in A$ \vspace{2mm}
    %\Statex
    \Statex \begin{center} \textbf{Initialization} \end{center}
    \State $c_{est} \gets 0, \boldsymbol{\lambda}_{est} \gets \boldsymbol{\omega}, \Bar{c} \gets \infty, \boldsymbol{\Lambda} \gets \text{columns of } \{\boldsymbol{I}_{n}, -\boldsymbol{I}_{n}\}$
    \State $T^l_{est} \gets N$ highest $g_{S_i(1,t)}(\boldsymbol{\lambda}_{est})$ for arg$\max_{i \in A} I_{sp,i}$
    \State $T^b \gets T_i \hspace{1mm} \forall i \notin$ arg$\max_{i \in A} I_{sp,i}$
    \State $c^b \gets \sum\nolimits_{i \in A, j=1}^{k_i^b} I_{sp,i} b_i$
    %\State $\boldsymbol{\omega}^b = \sum\nolimits_{i \in A} \sum\nolimits_{j=1}^{k_i^b} \Tilde{\boldsymbol{\Gamma}}_{i}(t_{i,j}) \text{arg }g_{S_i(1,t_{i,j})}(\boldsymbol{\omega}) $
    \Statex \vspace{-2mm}
    \Statex \begin{center} \textbf{Iterative Refinement} \end{center}
    \While{$c_{est} \leq c^b$ and $\text{arg} \hspace{1mm} g_{S^*(c^b,T^b)} (\boldsymbol{\lambda}_{est}) \not\parallel \boldsymbol{\omega}$}
        \State $c_{est}, \boldsymbol{\lambda}_{est} \gets$ solve SOCP Eq. (\ref{eq: RST SOCP}), neglecting $T^l_{est}$
        \While{$c_{est} < c^b$}
                \State Remove $t \in T^b$ with smallest $g_{S_i(1,t)}(\boldsymbol{\lambda}_{est})$
        \EndWhile
        \State $\Bar{c} \gets c^b$, add $\boldsymbol{\lambda}_{est}$ to $\boldsymbol{\Lambda}$
    \EndWhile
    \While{$c_{est} > c^b$ \& $|\Delta\Bar{c}|/c_{est} > \epsilon_{\Bar{c}}$}
        \State $c_{est}, \boldsymbol{\lambda}_{est} \gets$ solve SOCP Eq. (\ref{eq: RST SOCP})
        \State Remove $t \in T^l_{est}$ where Eq. (\ref{eq: solver constraint}) $< 1 - \epsilon_{remove}$
        \State Add $t \in T^l$ to $T^l_{est}$ where Eq. (\ref{eq: solver constraint}) $\geq 1 + \epsilon_{cost}$
        \If{ Eq. (\ref{eq: solver constraint}) $\leq 1 + \epsilon_{cost} \hspace{1mm} \forall t \in T^l_{est}$} 
            \State $\Bar{c} \gets c_{est}$, Add $\boldsymbol{\lambda}_{est}$ to $\boldsymbol{\Lambda}$
        \EndIf
    \EndWhile
    \Statex \vspace{-2mm}
    \Statex \begin{center} \textbf{Control Input Extraction} \end{center}
    \State $\alpha_{i,j} \gets$ minimize: $\boldsymbol{\omega}_{err}^T\boldsymbol{Q}\boldsymbol{\omega}_{err}$
    \Statex \hspace{9.5mm} subject to: $\boldsymbol{\omega}_{err} \hspace{-0.5mm} = \boldsymbol{\omega} - \hspace{-1mm} \sum\nolimits_{i \in A, j=1}^{k_i^b} \hspace{-0.5mm} \alpha_{i,j} \Hat{\boldsymbol{\omega}}_{i,j}$ \vspace{1mm}
    \Statex \hspace{15mm} $ \Hat{\boldsymbol{\omega}}_{i,j} = \text{ arg }g_{S_i(1,t_{i,j})} (\boldsymbol{\lambda}_{est}), \hspace{1mm} 0 \leq \alpha_{i,j} \leq b_i$ \vspace{1mm}
    \State $\boldsymbol{u}_{opt}(t) \gets \alpha_{i,j} \text{arg }g_{U_i(1,t_{i,j})}(\Tilde{\boldsymbol{\Gamma}}_i^T(t_{i,j}) \boldsymbol{\lambda}_{est})$
    \Statex
    \State $\textbf{if } ||\boldsymbol{\omega}_{err}||_2 / ||\boldsymbol{\omega}||_2 > 0.01\% \textbf{ then } \text{go to Line 2}$ 
    \Statex $\textbf{Return: } \boldsymbol{u}_{opt}(t)$
\end{algorithmic}
\end{algorithm}

As mentioned by Koenig and D'Amico, Initialization must result in a set of maneuver times that can reach $\boldsymbol{\omega}$ to ensure robust solver convergence to an optimum \cite{koenig_RST}. To satisfy this condition, Initialization assumes that an actuator exists that is significantly less efficient than the other actuators and has negligible magnitude constraints. This ``inefficient actuator'' may be imaginary or real for the purposes of the use-case. Initialization finds an initial guess of the optimal maneuvers times in $T^l$ by estimating the solution of Eq. (\ref{eq: RST SOCP}) as the direction of $\boldsymbol{\omega}$, evaluating the contact function Eq. (\ref{eq: g_U}) for the ``inefficient'' actuator over a subset of times in $T$, and adding the $N$ highest evaluation times to the initial guess $T^l_{est}$ (KD Algorithm 1, Alg. \ref{alg: solver} Line 2). All other actuator maneuver times are added to the initial guess $T^b$ (Alg. \ref{alg: solver} Line 3). $\Bar{c}$ is set at an extremely large quantity, and $\boldsymbol{\Lambda}$ is initialized as a series of unit vectors in the positive and negative direction along each dimension of $\boldsymbol{\omega}$. This approximates $S^*(c^b,T^b)$ as a polygon with vertices on each dimensional axis, ensuring that $g_{S^*(c^b,T^b)}(\boldsymbol{\lambda})$ has an initial non-zero value for all directions of $\boldsymbol{\lambda}$. This polygon is also a lower bound on the reachability of $g_{S^*(c^b,T^b)}(\boldsymbol{\lambda})$ that is improved as more $\boldsymbol{\lambda}$ are added to $\boldsymbol{\Lambda}$. 

Iterative Refinement updates $T^l_{est}$, $T^b$, $\Bar{c}$, and $\boldsymbol{\Lambda}$ by solving Eq. (\ref{eq: RST SOCP}) with Eq. (\ref{eq: solver constraint}) as the constraint to find $c_{opt}$ and $\boldsymbol{\lambda}_{opt}$ for the current guess of optimal parameters. The exact procedure and exit condition of this refinement depends on the type of control problem considered, as $T^l_{est}$ will struggle to converge when $\Bar{c}-c^b$ becomes very small. Therefore, Iterative Refinement initially neglects $T^l_{est}$, assuming $g_{S^*(c,T)}(\boldsymbol{\lambda}) \approx g_{S^*(c^b,T^b)}(\boldsymbol{\lambda})$ (Alg. \ref{alg: solver} Lines 5-9). The solver then optimizes $T^b$ by removing times with the lowest contact evaluation Eq. (\ref{eq: g_U}) until $c_{est} \approx c^b$ and updates $\Bar{c}$ and $\boldsymbol{\Lambda}$. This approach enables the solver to satisfy magnitude constraint bounds implicitly, reducing the number of optimization variables at each iteration. Refinement ends when $c_{est} \approx c^b$ and the direction of optimal bounded maneuvers in pseudostate space is parallel to that of $\boldsymbol{\omega}$, a heuristic constraint used to minimize maneuver plan final state error. It is worth noting here that this procedure is only guaranteed to converge to a local optimum, as $\boldsymbol{\lambda}_{est}$ may change with the removal of times from $T^b$ and only removing the time with the smallest $g_{S_i(1,t)}(\boldsymbol{\lambda}_{est})$ on each iteration is guaranteed to be globally optimal. However, removing maneuvers one at a time is prohibitively computationally expensive, and the Validation will demonstrate that the optimality losses are small. 

If $c_{opt}$ exceeds the maximum possible $c^b$ found in Initialization, Iterative Refinement switches to two refinement loops (Alg. \ref{alg: solver} Lines 10-15). The inner loop (KD Algorithm 2, Alg. \ref{alg: solver} Lines 10-13) optimizes $T^l_{est}$ by removing times where $g_{S_i(1,t)}(\boldsymbol{\lambda}_{est})$ results in Eq. (\ref{eq: solver constraint}) $\leq 1-\epsilon_{remove}$ and adding times where $g_{S_i(1,t)}(\boldsymbol{\lambda}_{est})$ results in Eq. (\ref{eq: solver constraint}) $\geq 1 + \epsilon_{cost}$. This routine repeats until the highest evaluation of $g_{S_i(1,t)}(\boldsymbol{\lambda}_{est})$ in $T^l_{est}$ results in Eq. (\ref{eq: solver constraint}) being less than the user-specified optimality tolerance $\epsilon_{cost}$. The outer loop updates $\Bar{c}$ and $\boldsymbol{\Lambda}$ and exits when the change in $\Bar{c}$ is very small, an operational condition indicating convergence (Alg. \ref{alg: solver} Lines 10 and 15). Again, magnitude constraint bounds are satisfied implicitly through $g_{S^*(c^b,T^b)}(\boldsymbol{\lambda})$ reachability. This routine converges monotonically when $\Bar{c}-c^b$ is not small and, on convergence, is guaranteed to find the global optimum for the discretized control problem Eq. (\ref{eq: full problem}) within the user-specified tolerance $\epsilon_{cost}$. 

Returning to Initialization, the ``inefficient actuator'' approach promotes the efficient, robust convergence of Iterative Refinement. By initially estimating $g_{S^*(c^b,T^b)}(\boldsymbol{\lambda})$ at the maximum possible $c^b$, the solver uses few iterations to determine whether the problem can be solved with local or global optimality. Additionally, this strategy enables implicit magnitude constraint satisfaction, minimizing the number of optimization variables in each iteration. From this point, both optimization routines monotonically decrease the estimated cost $\Bar{c}$ until a minimum is reached. For locally optimal solutions, the estimated cost is simply the combined cost of maneuver times in $T^b$. This begins at the maximum possible value and is decreased until $\boldsymbol{\omega} \not\in S^*(c^b,T^b)$. For globally optimal solutions, the initial infinite guess of $\Bar{c}$ causes the solver to first optimize an approximately linear problem, only considering the reachability of times in $T^l_{est}$. As $\Bar{c}$ decreases on successive iterations, the relative dynamic effect of the maneuvers in $T^b$ in the constraint Eq. (\ref{eq: solver constraint}) increases until $\Bar{c}$ converges. This interaction is also present in $\boldsymbol{\Lambda}$, where successive iterations produce a better approximation of $g_{S^*(c^b,T^b)}(\boldsymbol{\lambda})$ and increase the dynamic effect near $\boldsymbol{\lambda}_{est}$.

Control Input Extraction (KD Algorithm 3) solves the optimal maneuvers for times in $T^l_{est}$ and $T^b$. Maneuver directions are computed analytically through Eq. (\ref{eq: arg g_U}) using the optimal $\boldsymbol{\lambda}_{est}$ resulting from Iterative Refinement. Magnitudes $\alpha_{i,j}$ are found as the solution to a simple Quadratic Program (QP) that minimizes the square of the pseudostate error weighted by positive definite matrix $\boldsymbol{Q}$. Maneuver times are limited to those in $T^l_{est}$ and $T^b$ to implicitly ensure optimal maneuvering. The constraints $b_i$ are included in this step to satisfy the problem constraints.

Finally, a single run of the Initialization, Iterative Refinement, and Control Input Extraction routine will sometimes lead to a $\boldsymbol{\lambda}_{opt}$ that satisfies the user-defined optimality conditions but a maneuver sequence that does not accurately achieve the desired $\boldsymbol{\omega}$. This is caused by the nonlinearity of maneuver times in $T^b$, as well as the simultaneous iterative refinement of many variables between $T^l_{est}$, $T^b$, $\boldsymbol{\lambda}_{est}$, $\Bar{c}$, and $\boldsymbol{\Lambda}$. These inaccuracies are then exaggerated by the decoupling of the optimal maneuver directions in Iterative Refinement from the optimal maneuver magnitudes in Control Input Extraction. To ensure robust convergence, the optimal solution will be checked for convergence before outputting from the proposed solver, defined as achieving $\boldsymbol{\omega}$ with less than 0.01\% residual error (Alg. \ref{alg: solver}, Line 18). If the solved maneuver plan does not meet this condition, the proposed solver is re-initialized with the current $c_{est}$, $\boldsymbol{\lambda}_{est}$, $\Bar{c}$, and $\boldsymbol{\Lambda}$ for additional refinement until Alg. \ref{alg: solver} fully converges to the optimal solution.

Overall, the proposed solver provides computational effort advantages over direct methods by iteratively solving an optimization problem with far fewer variables, resulting in a global or near optimal solution. Unlike SCP, this gain does not come at the loss of control problem fidelity. Furthermore, the proposed solver is robust and scalable to increases in the number of maneuver times and actuators, as an increase in optimization variables does not directly increase the size of $T^l_{est}$ or $\boldsymbol{\Lambda}$. These advantages may deteriorate in two extreme cases. First, direct optimization may take less algorithmic runtime to solve a control problem with very few maneuver times and actuators than the proposed solver takes to iteratively converge $\Bar{c}$ and $\boldsymbol{\Lambda}$. Second, a poorly conditioned control problem that incorporates many actuators for a relatively small $\boldsymbol{\omega}$ may impact performance, primarily causing additional iterations to converge $\boldsymbol{\Lambda}$.

\section{Validation}

The capabilities of the proposed approach are demonstrated comparatively against solvers from the literature through a detailed illustrative use-case scenario and Monte Carlo analysis of randomized actuator characteristics. This validation will focus on the field of DSS and the relative orbit control between multiple spacecraft. DSS considers the motion of a deputy spacecraft relative to and linearized about a reference orbit of a virtual or real non-maneuvering chief. Two state representations are commonly used: relative position and velocity in Radial-Tangential-Normal (RTN) and quasi-nonsingular Relative Orbital Elements (ROE) \cite{damico_phd}. RTN is a cartesian frame whose origin is defined at the chief and whose axes are aligned radially from the central body of gravitation, normally along the chief's angular momentum vector, and tangentially to complete the right-handed triad.  RTN is commonly used to describe deputy control actions. ROE is an Integration Constant state representation valid for orbits of arbitrary eccentricity, defined as
\begin{equation} \label{eq: ROE}
     \boldsymbol{x} =  
    a_c \begin{bmatrix}
    \delta a & \delta \lambda & \delta e_x & \delta e_y & \delta i_x & \delta i_y
    \end{bmatrix},
\end{equation} 
\noindent where $a_c$ is the chief semi-major axis, $\delta a$ is the relative semi-major axis, $\delta \lambda$ is the relative mean longitude, and $\delta e_x$, $\delta e_y$, $\delta i_x$, and $\delta i_y$ are the relative eccentricity vector $\delta\boldsymbol{e}$ and relative inclination vector $\delta\boldsymbol{i}$ components. The quasi-nonsingular ROE relative motion model is completely described in prior work by Koenig, Guffanti, and D'Amico \cite{koenig_STM}.

Validation will incorporate two solvers for comparative assessment of our solver's optimality and numerical efficiency. Each algorithm is run on the same hardware, using a 3.20GHz processor and 16GB RAM. First, the MOSEK interior point solver within the CVX software package generates optimal solutions to SOCPs, QPs, Linear Programs (LPs), and semidefinite programs (SDPs)  \cite{boyd}. The MOSEK ``Direct Solver'' solves Eq. (\ref{eq: full problem}) to compare the proposed iterative approach to a single solution of the entire original control problem, similar to the approach taken by Acikmese \cite{Acikmese}. Second, a simple SCP approach, inspired by previous work by Chari et al., is designed to demonstrate a common on-board implementation of optimal control that reduces numerical load \cite{chari}. The ``SCP Solver'' introduces maneuver time as an optimization variable and solves successive convex problems linearized with a first-order Taylor series expansion, given as
\begin{align}
    \text{minimize: }& \sum\nolimits_{i \in A, j=1}^{k_i} I_{sp,i} f_i(\boldsymbol{u}_{i,j},t_{i,j}) + c_{tr} + c_{vc} \label{eq: scp} \\
    \text{subject to: }& c_{tr} = \sum\nolimits_{i \in A, j=1}^{k_i} \beta_{tr} \left( ||\Delta \boldsymbol{u}_{i,j}||_2 + |\Delta t_{i,j}|  \right), \hspace{4mm} c_{vc} = \sum\nolimits_{i \in A, j=1}^{k_i} \beta_{vc} ||\boldsymbol{\nu}_{i,j}||_1, \hspace{4mm} f_{i}(\boldsymbol{u}_{i,j},t_{i,j}) \leq b_i, \nonumber \\
    & \boldsymbol{\omega} = \sum\nolimits_{i \in A, j=1}^{k_i} \Tilde{\boldsymbol{\Gamma}}_i(t_{i,j})\boldsymbol{u}_{i,j} + \Tilde{\boldsymbol{\Gamma}}_i(t_{i,j})\Delta \boldsymbol{u}_{i,j} + \tfrac{\partial}{\partial t}\Tilde{\boldsymbol{\Gamma}}_i(t_{i,j})\boldsymbol{u}_{i,j}\Delta t_{i,j} + \boldsymbol{\nu}_{i,j}, \nonumber 
\end{align}
where hyperparameter $\beta_{tr}$ tunes the linear trust region, $\boldsymbol{\nu}$ is a virtual control slack term to handle artificial infeasibilities and hyperparameter $\beta_{vc}$ tunes the virtual control. This setup assumes that non-impulsive maneuvers happen continuously throughout the control horizon, such that any maneuver beginning at $t_{i,j}$ is of duration $\Delta t_{i,j} = t_{i,j+1}-t_{i,j}$. The partial derivative $\tfrac{\partial}{\partial t}\Tilde{\boldsymbol{\Gamma}}_i(t_{i,j})\boldsymbol{u}_{i,j}$ is taken numerically using a central finite difference approximation with a 1s time step. The SCP Solver is initialized by a solution of Eq. (\ref{eq: full problem}) with maneuver times evenly spaced and outputs a locally optimal maneuver plan when the change in cost of Eq. (\ref{eq: scp}) between iterations is beneath a threshold $\Delta c_{tol}$ or at a maximum number of iterations $K$. For this validation, the SCP Solver will consider 100 maneuver times for each actuator and will use the hyperparameter values $\beta_{tr} =$ 1e-6, $\beta_{vc} = 10$, $\Delta c_{tol}$ = 1e-10, and $K = 20$. For our proposed solver, Initialization searches every 10 times in $T_i$ and takes the $N = 10$ highest contact function evaluation times. Iterative Refinement will define the exit conditions $\text{arg} \hspace{1mm} g_{S^*(c^b,T^b)} (\boldsymbol{\lambda}_{est}) \not\parallel \boldsymbol{\omega}$ as greater than $1^\circ$ and $\epsilon_{\Bar{c}}$ as 1e-5.  Control Input Extraction will use an identity matrix for $\boldsymbol{Q}$, and the optimality hyperparameters are set as $\epsilon_{cost} = \epsilon_{remove} = 0.01$. The SOCP Eq. (\ref{eq: RST SOCP}) in Iterative Refinement, the QP in Control Input Extraction, and Eq. (\ref{eq: scp}) in the SCP Solver are all solved by MOSEK.

\subsection{Hybrid Control in Distributed Space Systems}

The performance of the proposed approach is illustrated here through a real-world use case for DSS on the Space Weather Atmospheric Reconfigurable Multi-scale EXperiment (SWARM-EX) \cite{swarm-ex2}. The SWARM-EX mission will use a novel swarm of three 3U CubeSats in Low Earth Orbit (LEO) to take distributed ionospheric and thermospheric space weather measurements, requiring multiple changes of nearly 1000km in inter-spacecraft separation that are not possible under the limits of CubeSat cold gas propulsion. The primary perturbative force in LEO behind J2 is atmospheric drag, and modulating differences in DSS spacecraft attitude produces differential drag, which can be modeled as a low-magnitude, continuous relative control action. Therefore, SWARM-EX will use simultaneous drag and propulsive control, or hybrid control, to accomplish its mission objectives, as drag maneuvers have little or no propellant cost and higher-thrust propulsive maneuvers provide the control authority drag lacks.

This illustrative scenario will feature a large change in along-track separation between a chief and deputy spacecraft. The reconfiguration is defined by a chief initial Keplerian orbital element state $\boldsymbol{\alpha}_{c} = [a_c,e_c,i_c,\Omega_c,\omega_c,M_c]$, given as
\begin{align}
    \boldsymbol{\alpha}_{c} =& 
    \begin{bmatrix}
        6798\text{km} & 0.001 & 51^\circ & 0^\circ & 0^\circ & 90^\circ
    \end{bmatrix},
\end{align}
and a deputy ROE pseudostate, given as
\begin{equation}
    \hspace{-1mm} \boldsymbol{\omega} =
    \begin{bmatrix}
        0.025 & \hspace{-1.5mm} -110 & \hspace{-1.5mm} -0.07 & \hspace{-1.5mm} -0.03 & \hspace{-1mm} 0.05 & \hspace{-1mm} 0.11 
    \end{bmatrix} \text{km,}
\end{equation}
over a control horizon of 100 orbits. The deputy has two modes of actuation, a single cold-gas thruster and differential drag, whose parameters are summarized in Table \ref{tab: swarmex parameters}. Differential drag is a directionally-constrained maneuver, acting only in the positive or negative Tangential direction, while the thruster can be aligned in any RTN attitude. The control domain for each actuator $T_i$ evenly discretizes the control horizon into 100s intervals, resulting in 5579 candidate maneuver times per actuator. 
\begin{table}[t]
    \centering
    \caption{SWARM-EX Control Model. }
    \begin{tabular}{c|c c c c c c}
        Actuation & Type & Cost Function & $I_{sp}$ & $b_i$ \\
        \hline
        Propulsion & Impulsive & L2-norm & 1 & 0.1m/s \\
        Differential Drag & Continuous &  L2-norm & 1e-10 & 2e-7m/s
    \end{tabular}
    \label{tab: swarmex parameters}
\end{table}
\begin{figure}[t!]
    \centering
    \includegraphics[width=0.6\linewidth]{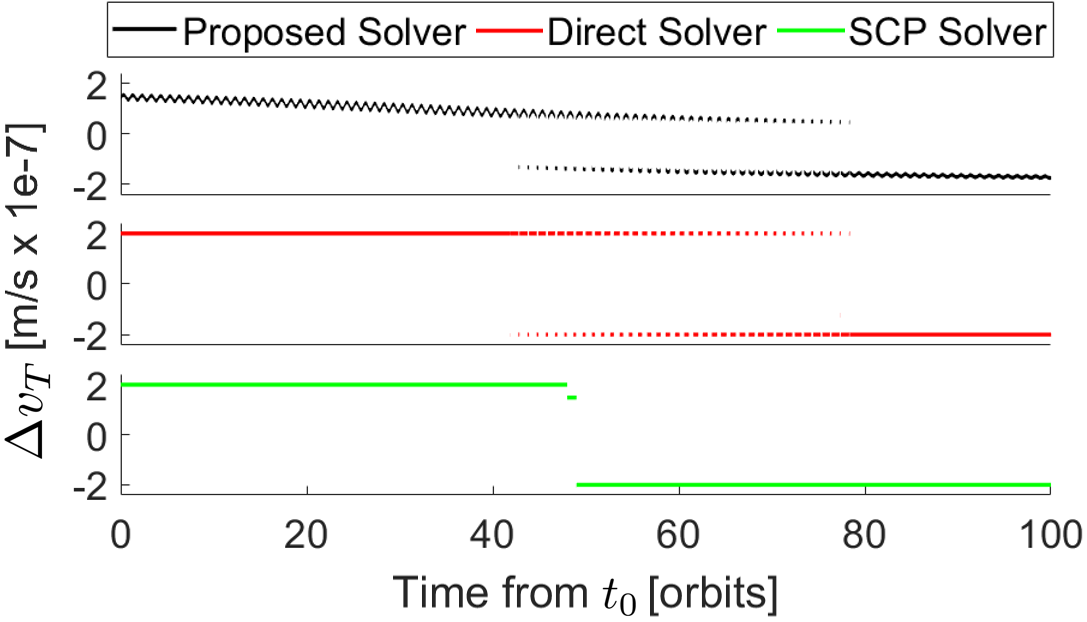}
    \caption{Differential drag maneuver plans solved for SWARM-EX validation scenario. Drag is modeled as a zero-cost, magnitude-constrained continuous actuator, resulting in a bang-bang optimal control law.}
    \label{fig: drag maneuver plan}
\end{figure}

Our solver efficiently finds a maneuver plan in 16 solution iterations of the SOCP in Iterative Refinement, requiring a 24.14s runtime to accomplish solver setup (i.e. pre-computing the dynamics model) and execution. Initialization identifies propulsion as the ``inefficient'' actuator and places all candidate maneuver times for differential drag in $T^b$. In the first iteration, the proposed solver finds that $\boldsymbol{\omega}$ is not achievable using differential drag alone and switches to combined $T^l$ and $T^b$ refinement. The solver uses an additional 15 iterations to optimize $T^l_{est}$ and monotonically decrease $\Bar{c}$ to its optimal value. Optimal maneuver directions are then found through Eq. (\ref{eq: arg g_U}) using the $\boldsymbol{\lambda}_{est}$ at the convergence of Iterative Refinement. Optimal magnitudes and magnitude constraint satisfaction are finally solved by the Control Input Extraction QP, and the resulting maneuver plan meets the convergence criteria of $<0.01\%$ normalized $\boldsymbol{\omega}$ error. In contrast, the Direct Solver requires 201.46s of runtime to compute a single direct optimization of 72528 variables and 33480 equality constraints. The SCP Solver converges to a locally optimal solution in 4 iterations, solving 4084 variables and 1006 equality constraints at each iteration, and 10.48s of runtime. Concerning optimality, the proposed solver finds a maneuver plan cost of 0.012583m/s, while the Direct Solver finds a cost of 0.012279m/s. Therefore, the proposed solver has produced an optimal cost within the user-defined tolerance $\epsilon_{cost}$. The SCP Solver finds an optimal maneuver plan cost of 0.013411m/s. Notably, the proposed solver identified a globally optimal solution almost as fast as the SCP Solver identified a locally optimal solution. This demonstrates that the proposed approach is well suited for control problems that supplement high cost actuation with efficient, low magnitude maneuvering, a control problem common in DSS. The resulting differential drag maneuver plans of the proposed solver, Direct Solver, and SCP Solver are displayed in Fig. \ref{fig: drag maneuver plan}.

These continuous control plans further support the conclusions made above. The drawbacks of the SCP Solver are apparent, producing a much lower fidelity maneuver plan due to setting the number of maneuver times a-priori. In contrast, the proposed solver is able to solve a maneuver plan at the same fidelity and optimality as the Direct Solver, but requiring a similar computational effort to that of the SCP Solver. The differences in the maneuver plans found by the proposed solver and Direct Solver do not indicate that the proposed solver solution is not optimal, but rather that the optimal maneuver plan is not unique.

\subsection{Monte Carlo Analysis}
\begin{table}[b]
    \centering
    \caption{Uniform distribution bounds for randomized control problem parameters in Monte Carlo analysis. }
    \begin{tabular}{c|c c c c c c}
         & $a_c$ & $e_c$ & $i_c,\Omega_c,\omega_c,M_c$ & $t_f$ & $I_{sp,i}$ & $b_i$ \\
        \hline
        Min & 6700km  & 1e-3 & 0      & 2 orbits  & 1e-5 & \{1e-6,1e-4\}m/s \\
        Max & 40000km &  0.7 & $2\pi$ & 10 orbits & 1e-2 & \{1e-4,1e-2\}m/s
    \end{tabular}
    \label{tab: Monte Carlo parameters}
\end{table}

The advantages of the proposed approach are numerically validated here through two Monte Carlo analyses. The ``Globally Optimal'' Monte Carlo analysis will analyze the globally optimal solutions provided by Iterative Refinement (Alg. \ref{alg: solver}, Lines 10-15), while the ``Locally Optimal'' analysis will analyze the locally optimal solutions (Alg. \ref{alg: solver}, Lines 5-9). Each analysis applies the proposed solver, Direct Solver, and SCP Solver to 200 randomized, three actuator control problems, drawn from uniform probability distributions between the bounds given in Table \ref{tab: Monte Carlo parameters}. Pseudostate ROE are drawn from a zero-mean, 1km standard deviation Gaussian distribution. Each actuator is modeled with an L2-norm cost function as either impulsive or continuous with equal probability. Two of the actuators have randomized characteristics drawn from Table \ref{tab: Monte Carlo parameters}, using the smaller $b_i$ distribution bounds for the Globally Optimal analysis and the larger bounds for the Locally Optimal analysis. The third actuator is held at a constant $I_{sp,i}$ = 1 and $b_i$ = 1m/s across all scenarios to meet the requirement for Initialization. The control domain for each actuator $T_i$ in the proposed solver and Direct Solver is evenly discretized into 100s intervals, resulting in a range of 13527 to 134784 variables and 6018 to 59910 equality constraints in the Direct Solver. Each iteration of the SCP Solver optimizes 4239 variables and 2106 equality constraints. The results of the Monte Carlo analysis are displayed in Table \ref{tab: Monte Carlo results}, where optimality is taken relative to the cost found by the Direct Solver.
\begin{table}[t]
    \centering
    \caption{Algorithm performance metrics of the Validation solvers in each Monte Carlo analysis.}
    \begin{tabular}{c|c c c | c c c}
        & \multicolumn{3}{c}{Optimality} & \multicolumn{3}{c}{Algorithm Runtime (s)} \\
        Solver& Min & Mean & Max & Min & Mean & Max \\
        \hline
        & \multicolumn{6}{c}{Globally Optimal Monte Carlo} \\ 
        \hline
        Proposed & 1.0000 & 1.0021 & 1.0092 & 4.01 & 30.45 & 413.46 \\
        SCP & 1.0426 & 46.9254 & 1566.6 & 6.80 & 12.71 & 85.05 \\
        Direct & - & - & - & 4.58 & 55.88 & 490.42 \\
        \hline
        & \multicolumn{6}{c}{Locally Optimal Monte Carlo} \\
        \hline
        Proposed & 1.0122 & 2.0759 & 18.2699 & 10.85 & 39.55 & 162.14 \\
        SCP & 1.4667 & 19.4066 & 3059.5 & 9.28 & 12.95 & 71.27 \\
        Direct & - & - & - & 14.48 & 197.63 & 1035.2 \\
    \end{tabular}
    \label{tab: Monte Carlo results}
\end{table}

\begin{figure}[b!]
    \centering
    \begin{subfigure}{.49\linewidth}
        \centering
        \includegraphics[width=\linewidth]{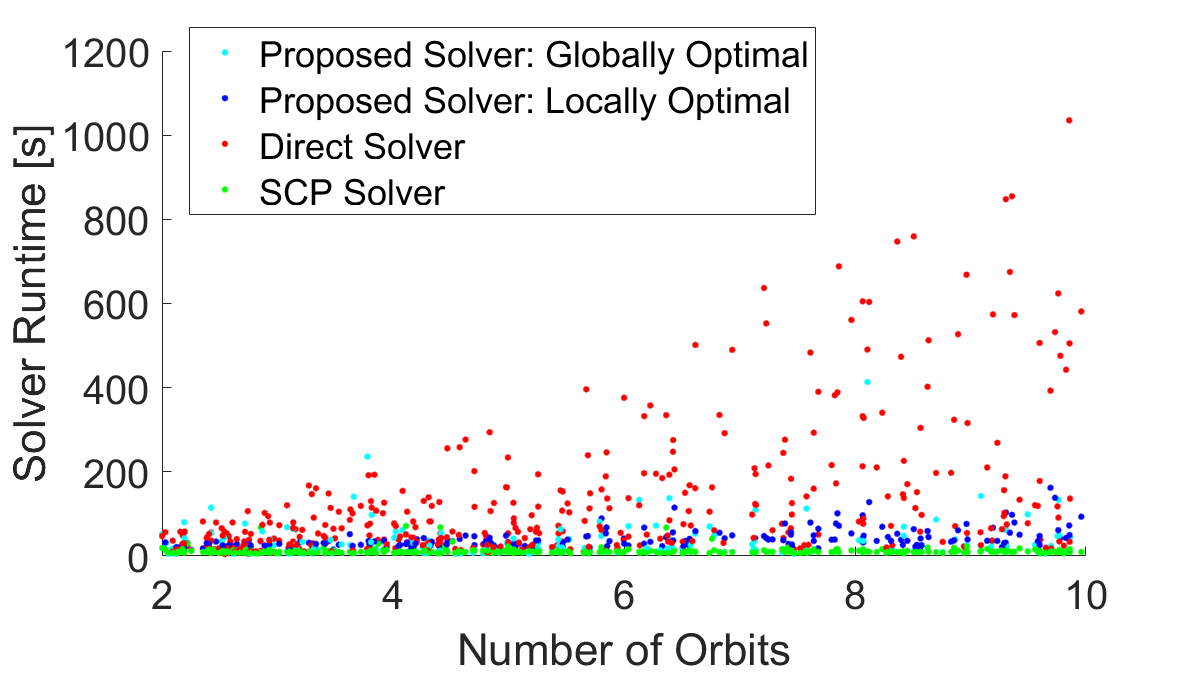}
        \caption{Solver runtimes.}
    \end{subfigure}
    \begin{subfigure}{.49\linewidth}
        \centering
        \includegraphics[width=\linewidth]{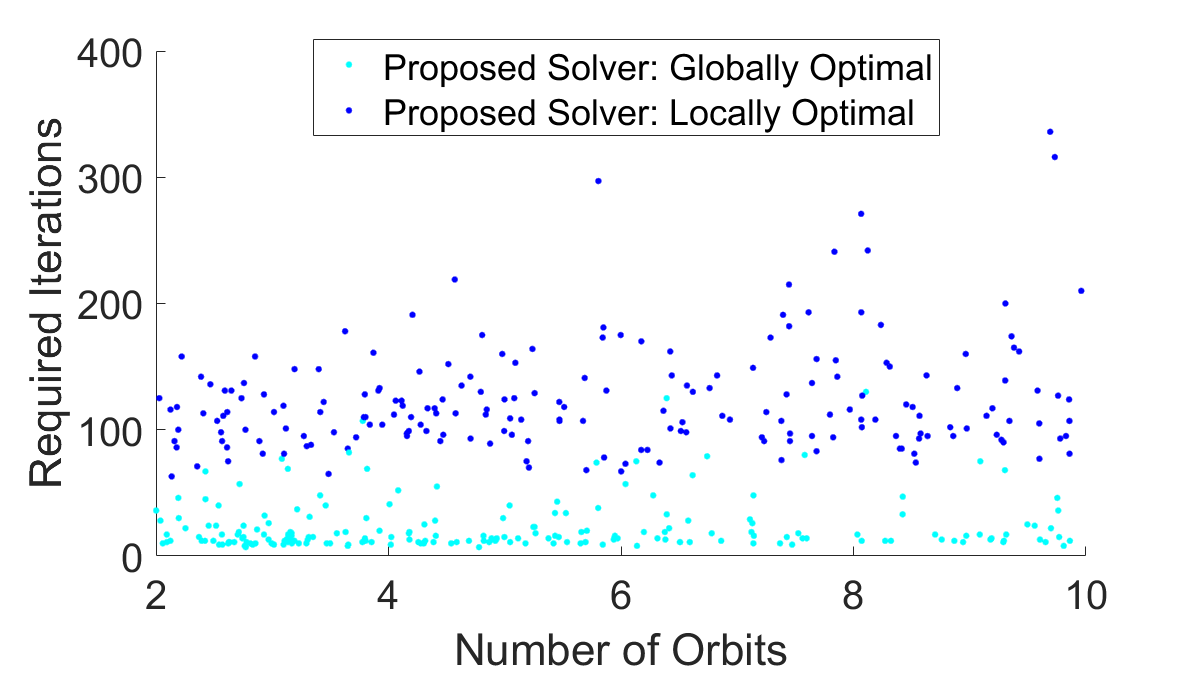}
        \caption{Required iterations for proposed solver convergence.}
    \end{subfigure}
    \caption{Algorithmic performance over the sampled control horizon across both Validation Monte Carlo analyses.}
    \label{fig: runtime trend}
\end{figure}

Several trends are apparent between the two Monte Carlo setups. Concerning optimality, our solver successfully finds a maneuver plan within the user-defined $\epsilon_{cost}$ of the optimal cost found by the Direct Solver for all Globally Optimal scenarios and a near-optimal maneuver plan for all Locally Optimal scenarios, with only 4 solutions beyond an order of magnitude of the Direct Solver cost. The SCP Solver is not able to guarantee this bound with its locally optimal approach, often finding costs over a magnitude greater than optimal. Concerning computational efficiency and robustness, each maneuver plan produced by the proposed solver satisfies the normalized residual error condition (Alg. \ref{alg: solver}, Line 18), demonstrating convergence for a variety of solver inputs. The proposed solver converges more efficiently than the Direct Solver across both Monte Carlos, often near the same efficiency as the SCP Solver. This result is especially apparent in Fig. \ref{fig: runtime trend}, comparing solver runtime and number of iterations for convergence to control horizon. The required runtime of both the proposed solver and the SCP Solver are consistent as control horizon, and the corresponding number of optimization variables, increases. The required iterations for proposed solver convergence are similarly consistent, despite the increased number of iterations for Locally Optimal solutions caused by neglecting $T^l_{est}$. In contrast, the Direct Solver runtimes become far less consistent when considering more optimization variables, with high-runtime outliers showing an exponential relationship. Overall, the proposed solver shows similar efficient convergence and robustness to control problem size as the SCP Solver while finding maneuver plans costs far closer to that found using the Direct Solver. Therefore, the proposed approach has accomplished the goals of this work: optimality with the algorithmic efficiency for real-time applications.

\section{Conclusion}

This paper presents a novel methodology for multi-actuator optimal control of Linear Time-Variant (LTV) systems that balances differing specific impulses and magnitude constraints. First, impulsive and continuous maneuvers are posed in identical, equivalent formulations to extend previous derivations of reachable set theory for a single impulsive actuator to multiple simultaneous forms of actuation. The control problem dynamics are then reformulated with respect to reachable sets, resulting in a distinction between maneuvers that scale linearly or nonlinearly. Linearly scaling maneuvers are those operating below their maximum magnitude, while nonlinearly scaling maneuvers operate at their maximum magnitude under a bang-bang control law. Optimality conditions are derived for both types of maneuvers, resulting in analytical expressions for optimal maneuver direction, optimal maneuver timing, and nonlinear maneuver dynamic effect. Finally, the proposed solver is built from these conditions to produce maneuver plans with local or global optimality and guaranteed maneuver constraint satisfaction. The algorithm iteratively refines the sets of optimal linear-scaling and nonlinear-scaling maneuvers until the user-defined optimality tolerances are satisfied and the residual error of the solved maneuver plan is minimal.

The proposed approach is validated through Monte Carlo analysis on general use-case scenarios in Distributed Space Systems (DSS) and on the Space Weather Atmospheric Reconfigurable Multi-scale EXperiment (SWARM-EX) mission. Comparing against solution approaches in the literature, the proposed solver finds maneuver plans at or near the optimal cost found by direct methods with algorithmic runtime similar to Sequential Convex Programming (SCP). Furthermore, the solver is shown to be highly efficient for actuator setups that supplement high cost actuation with efficient, magnitude-limited maneuvering. Overall, the proposed methodology shows promise for on-board DSS applications, as well as other systems governed by LTV dynamics, and further demonstrates the benefits of reachable set theory in designing optimal maneuver planners for real-time applications.

\section{Acknowledgment}
This work is supported by Blue Origin (SPO \#299266) as an Associate Member and Co-Founder of the Stanford’s Center of AEroSpace Autonomy Research (CAESAR). This article solely reflects the opinions and conclusions of its authors and not any Blue Origin entity.

\bibliography{references}

\end{document}